\documentclass[11pt]{amsart}
\usepackage[T1]{fontenc}
\usepackage{lmodern}
\usepackage{amsmath,amssymb,amsthm,microtype}
\usepackage{mathtools}
\mathtoolsset{showonlyrefs}
\usepackage{xcolor}
\usepackage{todonotes}
\usepackage[hidelinks]{hyperref}
\hypersetup{
  pdftitle={On the planar Khavinson--Shapiro conjecture},
  pdfsubject={Proof draft for independent checking}
}
\numberwithin{equation}{section}
\newtheorem{thm}{Theorem}[section]
\newtheorem{lemma}[thm]{Lemma}
\newtheorem{proposition}[thm]{Proposition}
\newtheorem{corollary}[thm]{Corollary}
\newtheorem{definition}[thm]{Definition}
\newcommand{\RR}{\mathbb R}
\newcommand{\ZZ}{\mathbb Z}
\newcommand{\im}{\operatorname{Im}}

\title[On the KS conjecture]
{A characterization of ellipses conjectured by Khavinson and Shapiro}
\author{Erik Lundberg}
\address{Department of Mathematics and Statistics, Florida Atlantic University,
Boca Raton, FL 33431, USA}
\email{elundber@fau.edu}
\author{Hermann Render}
\address{School of Mathematics and Statistics, University College Dublin,
Belfield, Dublin 4, Ireland}
\email{hermann.render@ucd.ie}
\date{}

\begin{document}

\begin{abstract}
We prove that the only bounded planar domains on which every real polynomial admits a harmonic polynomial with the same boundary values are the interiors of ellipses.
This establishes the planar case of the Khavinson--Shapiro conjecture.
We also derive related consequences concerning bijectivity of Fischer operators, finite-term
recurrences for Bergman orthogonal polynomials, Bergman projection acting on polynomials, and the solvability of functional equations.
\end{abstract}

\maketitle

\section{Introduction}

In 1837 Gabriel Lam\'e introduced ellipsoidal coordinates in
$\mathbb{R}^{3}$ \cite{Lame1837}
and used these coordinates to solve the Dirichlet problem%
\footnote{For general background on the classical Dirichlet problem,
we refer to \cite{ArGa01} and \cite{Gard93}.}
for the ellipsoid \cite{Lame1839}. One remarkable consequence of
his results is that when the boundary data are the restriction
of a polynomial, the solution is again a polynomial. Thus,
ellipsoidal domains $\Omega$ have the following property,
which we refer to as property \eqref{eq:KS}.
\begin{equation}\tag{KS}\label{eq:KS}
\begin{minipage}{0.88\linewidth}
For every polynomial $f$ with real coefficients, there exists a
harmonic polynomial $h$ with real coefficients such that
$f(\xi)=h(\xi)$ for all $\xi\in\partial\Omega$.
\end{minipage}
\end{equation}
This holds true in any dimension $n\geq2$ and is the first of many
notable potential theoretic properties of ellipsoids presented
in the survey \cite{KhavLundNotices}.

It is natural to ask whether any other domains in $\mathbb{R}^{n}$
share property \eqref{eq:KS}. The Khavinson--Shapiro conjecture
\cite{KS4} asserts that ellipsoids are the only bounded domains
with this property.

The aim of this paper is to present a proof of this conjecture
in dimension two.

\begin{thm}\label{thm:main}
Let $\Omega\subset\RR^2$ be a nonempty bounded domain. Suppose that for
every $f\in\RR[x,y]$ there is a harmonic polynomial $h$ such that
$h=f$ on $\partial\Omega$. Then $\Omega$ is the interior of
an ellipse.
\end{thm}

The original formulation of Khavinson and Shapiro \cite{KS4}
asks whether ellipsoids are the only bounded domains for which
entire data always give rise to entire harmonic solutions.
This formulation remains open, even in dimension two; the result above concerns the polynomial formulation of the conjecture that has also been attributed to \cite{KS4} in
\cite{BEKS2006} and subsequent papers \cite{PutSty,LuRe,KhavLundNotices}.

F. Shao and W. Zhan recently presented a proof of Theorem~\ref{thm:main}
under the additional hypothesis that the boundary is a finite
union of pairwise disjoint Jordan curves
\cite[Theorem~1.1]{SZ}.
While some essential ideas in our paper emerged after reading
their work, our proof of Theorem~\ref{thm:main} avoids the
algebraic machinery in \cite{SZ}. Instead, we follow the framework
developed in earlier work on the Khavinson--Shapiro conjecture
\cite{KS4,Render,LuRe,Render2016,KhLu}, using a combination of primarily linear
algebra and elementary potential theory. 

The affirmative resolution of this conjecture has implications
in other areas of mathematics, including orthogonal polynomials,
operator theory, and functional equations.
We discuss these consequences in the concluding remarks (see Section \ref{sec:concl}).

Let us sketch the proof of Theorem \ref{thm:main}.
Much of our approach can be used to attack the Khavinson-Shapiro
conjecture for arbitrary dimension. We begin by describing the argument
in this general setting; we will indicate at the last step of this proof sketch where we need to specialize to dimension two. 

As noted by many authors,
property \eqref{eq:KS} immediately implies that the boundary
is contained in an algebraic hypersurface. Indeed, applying
\eqref{eq:KS} to $|x|^2=x_1^2+\cdots+x_n^2$ gives a harmonic
polynomial $u$ such that
\[
 \partial\Omega\subset\{|x|^2-u=0\}.
\]
By selecting suitable irreducible factors of $|x|^2-u$, one
obtains a polynomial $\psi$ whose zero set contains
$\partial\Omega$ and for which the Fischer operator
$F_{\psi}$ defined by $q\mapsto\Delta(\psi q)$ is surjective. Equivalently, every polynomial $f$ admits
a Fischer decomposition
\[
 f=\psi q+h,\qquad \Delta h=0,
\]
with polynomial ``quotient'' $q$ and harmonic polynomial ``remainder'' $h$.
Hence, to prove the
Khavinson-Shapiro conjecture it suffices to show that surjectivity of
$F_{\psi}$ implies $\deg\psi\leq2.$ Note that this reformulation of the problem is now purely algebraic and no longer refers explicitly to the Dirichlet problem for $\Omega$
(the only connection is that $\partial\Omega$ is contained in the zero set of
$\psi$).

Now suppose, in order to reach a contradiction, that
$t:=\deg\psi>2$, and write the polynomial $\psi$ as a sum of homogeneous polynomials
\[
 \psi=\psi_t+\psi_{t-1}+\cdots+\psi_0,
\]
where $\psi_j$ denotes the homogeneous part of degree $j$.
The Fischer decomposition of the quadratic datum gives
\[
 |x|^2=\psi r+u.
\]
Setting $d=\deg u$, comparison of degrees gives $d\ge t$,
and comparison of leading homogeneous terms leads to the crucial observation that 
$\psi_t$ divides the leading homogeneous part $u_d$ of $u$, i.e., $\psi_t$ is a \emph{harmonic divisor}.

Our previous work on quasi-degree-preserving Fischer operators
\cite{LuRe} supplies a polynomial datum whose harmonic
solution has much larger degree. More precisely,
Theorem~\ref{thm:LR} gives a nonzero polynomial $f$ with a
decomposition
\[
 f=\psi q+h,\qquad \Delta h=0,\qquad
 \deg h>\deg f+\deg u.
\]
The remaining task is to turn this large gap between degrees into
a contradiction.

A natural potential theoretic strategy for arriving at a contradiction is to bring
the maximum principle into play. The asymptotic Nullstellensatz,
presented in Section~\ref{sec:nullstell}, provides a way to pass from behavior
at infinity to boundary values: any polynomial tending to zero along
$\{\psi=0\}$ near infinity is divisible by $\psi$.
Thus, a harmonic polynomial of positive degree with this decay would
vanish on $\partial\Omega$, contradicting the maximum principle.

Hence, the problem reduces to constructing a polynomial with such decay, and this is where
we specialize to dimension two in order to utilize complex-variable representation of harmonic functions (it should also be stressed that this last step makes use of the explicit structure of harmonic divisors in the plane). Writing $h$ as the imaginary part of a complex polynomial $P$, we
apply the approximate-root construction from
\cite[Proposition~3.1]{PopescuPampu2003}, stated below as
Lemma~\ref{lem:approx-root}, to find a lower-degree polynomial $Q$
whose suitable power agrees with $P$ to sufficiently high order at
infinity.
The large gap between the degree of $h$ and $f$ then leads to the required decay near infinity for the imaginary part of the approximate-root $Q$.

\subsection*{Outline}
The proof of Theorem \ref{thm:main} sketched above will be carried out in three sections.  In Section~\ref{sec:Fischer},
we give the reduction of the conjecture to the setting of
Fischer decompositions, and we also recall our earlier result on large gaps
between degree of the solution and degree of the data. In Section~\ref{sec:nullstell}, we establish
the asymptotic Nullstellensatz.  Then we specialize to the plane in Section~\ref{sec:main}, where we finish the proof of Theorem~\ref{thm:main}.
We conclude the paper with some remarks and
applications in Section \ref{sec:concl}.

\section{Khavinson-Shapiro conjecture and Fischer decompositions}\label{sec:Fischer}

The goal of this section is to establish the following result that introduces the algebraic approach described above.

\begin{thm}[Reformulation in terms of Fischer decompositions]
\label{thm:reduction}
Let $\Omega\subset\RR^n$, $n\ge2$, be a nonempty bounded domain with property \eqref{eq:KS}, i.e., every real polynomial agrees on $\partial\Omega$
with a harmonic polynomial. Then there is a nonconstant polynomial
$\psi\in\RR[x_1,\ldots,x_n]$, such that
\[
 \partial\Omega\subset\{\psi=0\}.
\]
Moreover, every $f\in\RR[x_1,\ldots,x_n]$ admits a Fischer decomposition:
\begin{equation}\label{eq:decomposition}
 f=\psi q+h,\qquad q,h\in\RR[x_1,\ldots,x_n],\qquad \Delta h=0.
\end{equation}
\end{thm}

The following result from \cite{LuRe} relates existence of such Fischer decompositions to surjectivity of an associated Fischer operator.

\begin{proposition}
\label{prop:Fischer} Suppose $\psi$ is a polynomial. Then the operator $F_{\psi
}\left(  q\right)  :=\Delta\left(  \psi q\right)  $ is surjective if and only
if every polynomial $f$ admits a Fischer decomposition as in \eqref{eq:decomposition}.
\end{proposition}

\begin{proof}
Suppose that $F_\psi$ is surjective. Given a polynomial $f$,
choose a polynomial $q$ such that
\[
 \Delta(\psi q)=\Delta f.
\]
Then $h=f-\psi q$ is harmonic, as desired.

Conversely, given a polynomial $g$, choose a polynomial $f$
such that $\Delta f=g$, using the well-known surjectivity of
the Laplacian on polynomials. Writing $f$ in terms of its Fischer decomposition
$f = \psi q + h$ with $h$ harmonic, we have 
\[
 g=\Delta f=\Delta(\psi q)=F_\psi(q),
\]
showing that $F_\psi$ is surjective.
\end{proof}

The next result shows surjectivity of the Fischer operator under a technical admissibility assumption. 
Admissibility of an open set $\Omega\subset\mathbb R^d$ essentially requires its boundary $\partial \Omega$ to be locally
of codimension one: near no boundary point can $\partial \Omega$ be
contained in a finite union of common zero sets of distinct
irreducible polynomials.
More precisely, we recall the following definition from \cite{Render2016}.
Here $Z(f)$ denotes the zero set $\{x\in\mathbb R^d:f(x)=0\}$ of $f$.

\begin{definition}\label{defn:admissible}
We say that an open set $\Omega$ in $\mathbb{R}^{d}$ is \emph{admissible} if for every $x\in\partial\Omega$, every open neighborhood
$V$ of $x$, and every finite collection of pairs
\[
f_j,g_j\in\mathbb R[x_1,\ldots,x_d],\qquad j=1,\ldots,r,
\]
of nonconstant irreducible polynomials such that $
f_j\neq \lambda g_j$ for all $\lambda\in\mathbb R$,
one has
\[
\left(\partial\Omega\cap V\right)\setminus
\bigcup_{j=1}^r\left(Z(f_j)\cap Z(g_j)\right)\neq\varnothing.
\]
\end{definition}
For admissible open sets, property \eqref{eq:KS} has the following
characterization in terms of Fischer operators
\cite[Theorem~1]{Render2016}.
\begin{thm}\label{thm:admissible}
Let $\Omega\subset\mathbb R^d$ be a nonempty open set.
If $\Omega$ is admissible and has property\/ (KS), then there exists a
nonconstant polynomial $\psi\in \RR[x_1,\ldots,x_d]$ such that
\begin{enumerate}
\item[(i)] $\partial\Omega\subset\psi^{-1}\{0\}$;
\item[(ii)] the Fischer operator
$ \displaystyle F_\psi:\mathbb R[x]\to\mathbb R[x]$ defined by $F_\psi(q) :=\Delta(\psi q)$
is surjective.
\end{enumerate}
Conversely, if there exists a nonconstant polynomial $\psi$ satisfying
{\rm (i)} and {\rm (ii)}, then $\Omega$ has property\/ (KS).
\end{thm}

Using the following lemma, we will show that, in fact, admissibility is automatic for bounded domains satisfying property \eqref{eq:KS}.  This gives a strengthening of Theorem \ref{thm:admissible}, showing that the admissibility assumption can be dropped.  Theorem \ref{thm:reduction} then follows, in light of Proposition \ref{prop:Fischer}. 

\begin{lemma}
\label{lem:codim-two}
Let
\[
 S=\bigcup_{j=1}^N \bigl(Z(f_j)\cap Z(g_j)\bigr)
 \subset \mathbb R^n,
\]
where for each $j$ the polynomials $f_j,g_j\in
\mathbb R[x_1,\ldots,x_n]$ are nonconstant irreducible polynomials
and are not constant multiples of one another.  Then, for every
open ball $B\subset\mathbb R^n$, the set $B\setminus S$ is connected
and dense in $B$.
\end{lemma}

\begin{proof}
Throughout this proof, $\dim$ denotes semialgebraic dimension as in
\cite[Definition~2.8.1]{BCR98}. We first observe that
\[
   \dim\bigl(Z(f_j)\cap Z(g_j)\bigr)\le n-2.
\]
Indeed, if $\dim Z(f_j)\le n-2$, there is nothing to prove. Thus
suppose that $\dim Z(f_j)=n-1$. Since $f_j$ is irreducible,
\cite[Theorem~4.5.1]{BCR98} implies that every polynomial vanishing
on $Z(f_j)$ is divisible by $f_j$. In particular, $Z(f_j)$ is an
irreducible algebraic set; see
\cite[Theorem~2.8.3(ii)]{BCR98}.

Since $f_j$ and $g_j$ are irreducible and are not constant multiples
of one another, $g_j$ is not divisible by $f_j$. Hence $g_j$ does not
vanish identically on $Z(f_j)$, and
\[
        Z(f_j)\cap Z(g_j)
\]
is a proper algebraic subset of $Z(f_j)$. A proper algebraic subset
of an irreducible algebraic set has strictly smaller dimension; see
\cite[\S2.8]{BCR98}. Therefore
\[
   \dim\bigl(Z(f_j)\cap Z(g_j)\bigr)
   < \dim Z(f_j)=n-1,
\]
which proves the claim.

Since the dimension of a finite union of semialgebraic sets is the
maximum of their dimensions \cite[Proposition~2.8.5]{BCR98}, we have
\begin{equation}\label{eq:dimS}
        \dim S\le n-2.
\end{equation}
Thus $S$ has empty interior \cite[Proposition~2.8.4]{BCR98}, and
hence $B\setminus S$ is dense in $B$.

It remains to prove connectedness. Suppose that $B\setminus S$ were
disconnected. Since it is semialgebraic, its connected components are
semialgebraic; see \cite[Theorem~2.4.5]{BCR98}. Thus we may write
$B\setminus S$ as a disjoint union
\[
        B\setminus S=U_1\sqcup U_2,
\]
of nonempty semialgebraic open subsets $U_1,U_2$ of $B$.
Then \cite[Lemma~4.5.2]{BCR98} gives
\begin{equation}\label{eq:separator-dim}
        \dim\bigl(B\setminus(U_1\cup U_2)\bigr)\ge n-1.
\end{equation}
But
\[
        B\setminus(U_1\cup U_2)=B\cap S,
\]
which contradicts \eqref{eq:dimS} and \eqref{eq:separator-dim}.
Hence $B\setminus S$ is connected.
\end{proof}

\begin{thm}[Property (KS) implies admissibility]
\label{thm:KS-admissible}
Let $\Omega\subset\RR^n$, $n\ge2$, be a nonempty bounded domain satisfying property \eqref{eq:KS}, i.e., 
every real polynomial agrees on $\partial\Omega$
with a harmonic polynomial. Then $\Omega$ is admissible.
\end{thm}

\begin{proof}
Let $u$ be a harmonic polynomial whose boundary values on
$\partial\Omega$ are $|x|^2$, and put
\[
    v=u-|x|^2.
\]
Then
\[
    \Delta v=-2n,
    \qquad
    v=0 \quad\text{on }\partial\Omega.
\]
Since $\Omega$ is bounded, the minimum principle gives
\[
    v>0 \qquad\text{in }\Omega.
\]

Suppose, for the sake of contradiction, that $\Omega$ is not admissible.
Then, by Definition \ref{defn:admissible}, there exist
$p\in\partial\Omega$, an open neighborhood $B$ (which may be assumed to be an open ball) of $p$, and finitely
many pairs of nonconstant irreducible polynomials
$f_j,g_j$, $j=1,\ldots,N,$ with $f_j$ not a scalar multiple of $g_j$ such that 
\begin{equation}\label{eq:setS}
    \partial\Omega\cap B
    \subset
    S:=\bigcup_{j=1}^N
    \bigl(Z(f_j)\cap Z(g_j)\bigr).
\end{equation}

Since $f_j$ and $g_j$ are irreducible and are not constant multiples
of one another, they are relatively prime. Hence
Lemma~\ref{lem:codim-two} shows that $B\setminus S$ is connected
and dense in $B$.

The containment \eqref{eq:setS} implies $\partial\Omega\cap(B\setminus S)$ is empty, and hence
\[
    B\setminus S
    \subset
    \Omega\cup(\mathbb R^n\setminus\overline{\Omega}),
\]
where the two sets on the right are disjoint and open.
Since $p\in\partial\Omega$, the ball $B$ meets $\Omega$; and since
$S$ has empty interior, $B\setminus S$ meets $\Omega$ as well.
By connectedness of $B\setminus S$, it follows that
\[
    B\setminus S\subset\Omega.
\]

Consequently,
\[
    v>0 \qquad\text{on }B\setminus S.
\]
Since $B\setminus S$ is dense in $B$ and $v$ is continuous,
\[
    v\ge0 \qquad\text{on }B.
\]
But $p\in\partial\Omega$, so $v(p)=0$. Thus $p$ is a local minimum
of the polynomial $v$, which implies $\Delta v(p) \geq 0$ (since the Laplacian is the trace of the Hessian matrix), 
contrary to $\Delta v=-2n$. Therefore, $\Omega$ is admissible.
\end{proof}

\begin{proof}[Proof of Theorem \ref{thm:reduction}]
By Theorem~\ref{thm:KS-admissible}, the domain $\Omega$ is admissible.
Hence, Theorem~\ref{thm:admissible} provides a nonconstant polynomial
$\psi\in\mathbb R[x_1,\ldots,x_n]$ such that
$$
    \partial\Omega\subset\{\psi=0\},
$$
and the Fischer operator $F_\psi$ is surjective. By
Proposition~\ref{prop:Fischer}, we then have that every polynomial
$f$ admits a decomposition
$$
    f=\psi q+h,\qquad \Delta h=0.
$$
\end{proof}

The following special case of \cite[Theorem~1.3]{LuRe} will be used in the main proof to supply
data with a large gap between its degree and that of its solution. We include a proof of this special case for the convenience of the reader (the original result in \cite{LuRe} is formulated in the more general context of polyharmonic functions involving the iterated Laplacian). We note in passing that, for bounded simply-connected planar domains with $C^2$-smooth boundary,
the degree-gap criterion follows from
Khavinson and Stylianopoulos~\cite[Theorem~2.1]{KhSt}, building on the connection with Bergman orthogonal polynomials established by Putinar and Stylianopoulos~\cite{PutSty}.

\begin{thm}[Large gap between degrees]\label{thm:LR}
Let $\psi\in\RR[x_1,\ldots,x_n]$ be nonzero. Suppose there is a
constant $C>0$ such that every polynomial $f$ admits a decomposition
\[
 f=\psi q+h,\qquad \Delta h=0,\qquad
 \deg h \le\deg f+C.
\]
Then $\deg\psi\le2$.
\end{thm}

\begin{proof}
Suppose $t:=\deg\psi>2$, and enlarge $C$ to a positive integer.
Write $\mathcal P_m$ for the space of real polynomials of degree
at most $m$.

We first observe that, for every nonzero polynomial $v$ of degree $s$,
\begin{equation}\label{eq:square-degree}
 \deg\Delta(\psi\psi_t v)=s+2t-2.
\end{equation}
Indeed, otherwise the leading term $\psi_t^2v_s$ would be harmonic.
Orthogonality on the sphere would then give
\[
 0=\int_{S^{n-1}}(\psi_t^2v_s)v_s\,d\sigma
   =\int_{S^{n-1}}\psi_t^2v_s^2\,d\sigma>0,
\]
a contradiction.

For sufficiently large $m$, consider the subspace
\[
 E_m=\{q\in\mathcal P_{m+C}:
             \Delta(\psi q)\in\mathcal P_{m-2}\}.
\]
The map $q\mapsto\Delta(\psi q)$ sends $E_m$ onto
$\mathcal P_{m-2}$. In fact, every $g\in\mathcal P_{m-2}$ can be
written as $\Delta f$ with $f\in\mathcal P_m$, and the assumed
decomposition $f=\psi q+h$ gives
$g=\Delta(\psi q)$ with $\deg q\le m+C$. Hence
\[
 \dim\mathcal P_{m-2}\le\dim E_m.
\]

On the other hand, \eqref{eq:square-degree} gives
\[
 E_m\cap\bigl(\psi_t\mathcal P_{m+C-t}\bigr)
       =\psi_t\mathcal P_{m-2t}.
\]
Applying the dimension formula to these two subspaces of
$\mathcal P_{m+C}$, and using injectivity of multiplication by
$\psi_t$, yields
\[
 \dim E_m
 \le \dim\mathcal P_{m+C}
      -\dim\mathcal P_{m+C-t}
      +\dim\mathcal P_{m-2t}.
\]
Consequently,
\[
 \dim\mathcal P_{m-2}-\dim\mathcal P_{m-2t}
 \le
 \dim\mathcal P_{m+C}-\dim\mathcal P_{m+C-t}.
\]
Using $\dim\mathcal P_j=\binom{j+n}{n}$, we divide the
preceding inequality by $m^{n-1}/(n-1)!$ and take the limit
as $m\to\infty$ to obtain
\[
 2t-2\le t.
\]
Thus $t\le2$, a contradiction.
\end{proof}


\section{An asymptotic Nullstellensatz}\label{sec:nullstell}

We say that a real-valued function $f$ changes sign on a set $A$
if there exist $x,y\in A$ such that $f(x)$ and $f(y)$ are nonzero
numbers with different signs. Let $\psi\in\RR[x_1,\ldots,x_n]$
be a nonzero polynomial and write $\psi=\psi_1\cdots\psi_r$
as a product of irreducible polynomials in
$\RR[x_1,\ldots,x_n]$. Then $\psi$ is called square-free
if no $\psi_j$ is a constant multiple of $\psi_l$ for $l\ne j$.
In other words, $\psi$ does not have repeated irreducible factors.

Let us emphasize that the zero set
\[
 Z_\psi:=\{x\in\RR^n:\psi(x)=0\}
\]
is in general not connected, even if $\psi$ is irreducible;
see the examples on p.~60 in \cite{BCR98}.
Theorem~4.5.1 in \cite{BCR98} shows that an irreducible
polynomial $\psi_j$ changes sign on $\RR^n$ if and only if
its zero set has dimension $n-1$. This is also equivalent
to the existence of a nonsingular real zero.
Near any such zero, $\psi_j$ changes sign.

The following is a simple extension of
Theorem~4.5.1 in \cite{BCR98}; see also
\cite[Theorem~6 and the preceding discussion]{Render}.

\begin{proposition}\label{Factor}
Let $\psi=\psi_1\cdots\psi_r\in\RR[x_1,\ldots,x_n]$
be square-free, with irreducible factors $\psi_j$.
Assume that each $\psi_j$ changes sign on a given connected
open set $U_j$. Suppose that $f\in\RR[x_1,\ldots,x_n]$
vanishes on $Z_{\psi_j}\cap U_j$ for $j=1,\ldots,r$.
Then there exists $q\in\RR[x_1,\ldots,x_n]$ such that
\[
 f=q\psi_1\cdots\psi_r.
\]
\end{proposition}

We recall the following important result.

\begin{lemma}\label{lem:leading-factors}
Let $\psi$ be a nonzero homogeneous polynomial and a harmonic
divisor. Then $\psi$ is square-free and every nonconstant
real irreducible factor of $\psi$ changes sign.
\end{lemma}

\begin{proof}
Since $\psi$ is a harmonic divisor, we can find a polynomial
$q$ such that $f=\psi q$ is nonzero and harmonic.
Since $\psi$ is homogeneous, we may assume that $f$ and $q$
are homogeneous. We can factorize $f$ as
$f_1^{m_1}\cdots f_r^{m_r}$, where $f_1,\ldots,f_r$
are homogeneous irreducible polynomials.
By a theorem of Brelot and Choquet~\cite{BC,KhLu}, a nonzero
homogeneous harmonic polynomial cannot have a nonconstant
nonnegative factor. 
Thus, all multiplicities are equal to
one and each factor must change sign. The result follows
since $\psi$ is a factor of $f$.
\end{proof}

\begin{lemma}\label{lem:lifting}
Let $\psi\in\RR[x_1,\ldots,x_n]$, $n\ge2$, have degree $t\ge1$,
and let $\psi_t$ be its leading homogeneous part.
Suppose that $\theta\in S^{n-1}$ satisfies
\[
 \psi_t(\theta)=0,\qquad \nabla\psi_t(\theta)\ne0.
\]
Then for every positive integer $m$ there exist $r_m>m$
and $\theta_m\in S^{n-1}$ such that
\[
 \psi(r_m\theta_m)=0,\qquad
 |\theta-\theta_m|<\frac1m.
\]
\end{lemma}

\begin{proof}
Euler's identity shows that $\nabla\psi_t(\theta)$ is tangent
to the sphere. Since this gradient is nonzero, $\psi_t$
changes sign in every sufficiently small spherical
neighborhood of $\theta$.

Choose a connected spherical neighborhood $U$ of $\theta$
contained in the ball of radius $1/m$ about $\theta$,
and choose $\theta_1,\theta_2\in U$ such that
$\psi_t(\theta_1)$ and $\psi_t(\theta_2)$ are nonzero
with different signs. We have
\[
 \frac{1}{r^t}\psi(r\theta_j)
 =\psi_t(\theta_j)+\frac1r\psi_{t-1}(\theta_j)
   +\cdots+\frac1{r^t}\psi_0,
 \qquad j=1,2.
\]
We can therefore take $r_0$ sufficiently large that
$r^{-t}\psi(r\theta_j)$ and $\psi_t(\theta_j)$ have
the same sign for all $r\ge r_0$.
Choose $r_m>\max\{m,r_0\}$ and connect $\theta_1$ and
$\theta_2$ by a continuous path in $U$.
The intermediate value theorem gives a point $\theta_m$
on this path such that $\psi(r_m\theta_m)=0$.
Since $\theta_m\in U$, we have
$|\theta-\theta_m|<1/m$.
\end{proof}

The following result reformulates and generalizes to arbitrary
dimensions the result \cite[Lemma~6.2]{SZ}.
The preceding lifting lemma is a special case of
\cite[Lemma~2.6]{Vinzant2012}.

\begin{thm}[Asymptotic Nullstellensatz]\label{thm:decay}
Let $\psi\in\RR[x_1,\ldots,x_n]$, $n\ge2$, have degree $t\ge1$.
Assume that $\psi_t$ is square-free and that every nonconstant
real irreducible factor of $\psi_t$ changes sign.
If $R\in\RR[x_1,\ldots,x_n]$ satisfies
\begin{equation}\label{eq:decay}
 R(x)\longrightarrow0
 \qquad\text{as }|x|\longrightarrow\infty
 \text{ with }\psi(x)=0,
\end{equation}
then $\psi\mid R$.
\end{thm}

\begin{proof}
Let $M$ be the degree of $R\ne0$. Write
$R=R_M+\cdots+R_0$, where $R_j$ is homogeneous of degree $j$.
Let $\theta\in S^{n-1}$ satisfy
\[
 \psi_t(\theta)=0,\qquad \nabla\psi_t(\theta)\ne0.
\]
We claim that \eqref{eq:decay} implies $R_M(\theta)=0$.
Indeed, by Lemma~\ref{lem:lifting}, for every positive
integer $m$ there exist $r_m>m$ and $\theta_m\in S^{n-1}$
with $|\theta-\theta_m|<1/m$ such that
$\psi(r_m\theta_m)=0$. The homogeneous expansion of $R$
gives
\[
 |R_M(\theta_m)|
 \le \frac{|R(r_m\theta_m)|}{r_m^M}
      +\sum_{j=0}^{M-1}r_m^{j-M}|R_j(\theta_m)|.
\]
Taking the limit as $m\to\infty$, we obtain
$R_M(\theta)=0$. By homogeneity, $R_M$ vanishes at
every nonzero regular real zero of $\psi_t$.

Write $\psi_t=p_1\cdots p_r$ as a product of distinct
real irreducible factors. Each $p_j$ changes sign and
therefore has a smooth real hypersurface patch.
Such a patch cannot be contained in the zero set of
any other factor. We may consequently choose a small
ball $U_j$ on which all zeros of $p_j$ are regular
zeros of $\psi_t$ and $p_j$ changes sign.
Thus $R_M$ vanishes on $Z_{p_j}\cap U_j$ for every $j$.
Proposition~\ref{Factor} shows that $\psi_t\mid R_M$,
and in particular $M\ge t$.

Write $R_M=\psi_t Q_{M-t}$.
Subtracting $\psi Q_{M-t}$ from $R$ lowers its degree
without changing its values on $\{\psi=0\}$.
Repeating leaves a polynomial of degree less than $t$,
which must be zero by the same argument.
\end{proof}

For the application of the asymptotic Nullstellensatz in the next
section, it will be convenient to reformulate its decay hypothesis in
terms of limiting directions of the zero set at infinity.

\begin{lemma}\label{lem:directions}
Let $\psi\in\RR[x_1,\ldots,x_n]$, $n\ge2$, have degree $t\ge1$,
and let $\psi_t$ be its leading homogeneous part.
A polynomial $R\in\RR[x_1,\ldots,x_n]$ satisfies
\[
 R(x)\longrightarrow0
 \qquad\text{as }|x|\longrightarrow\infty
 \text{ with }\psi(x)=0
\]
if and only if, for each $\theta\in S^{n-1}$ with
$\psi_t(\theta)=0$ and every sequence $x_j=r_j\theta_j$
of zeros of $\psi$ with $r_j\to\infty$ and
$\theta_j\to\theta$, the values $R(x_j)$ converge to zero.
\end{lemma}

\begin{proof}
Clearly the condition is necessary.
For the converse, suppose that decay fails.
Then there exist $\varepsilon>0$ and a sequence of zeros
$x_j$ of $\psi$ such that $|x_j|\to\infty$ and
$|R(x_j)|\ge\varepsilon$ for every $j$.
Write $r_j=|x_j|$ and $\theta_j=x_j/r_j$.
Since the sphere is compact, we may pass to a subsequence
for which $\theta_j\to\theta\in S^{n-1}$.
Dividing $\psi(r_j\theta_j)=0$ by $r_j^t$ gives
\[
 0=\psi_t(\theta_j)+r_j^{-1}\psi_{t-1}(\theta_j)
   +\cdots+r_j^{-t}\psi_0.
\]
Taking the limit yields $\psi_t(\theta)=0$.
Our assumption therefore implies $R(x_j)\to0$,
contrary to $|R(x_j)|\ge\varepsilon$.
\end{proof}

\section{Proof of Theorem \ref{thm:main}}\label{sec:main}

Fix $\psi$ as in Theorem~\ref{thm:reduction}. It suffices to show that $\deg\psi\le2$, since this would immediately imply that $\{\psi=0\}$ is an ellipse with $\Omega$ being its interior.  Indeed, 
$\partial\Omega\subset\{\psi=0\}$ implies that
some connected component of $\{\psi\ne0\}$ is contained in $\Omega$ and is hence bounded. If
$\deg\psi\le2$, then such a bounded complementary component forces $\{ \psi=0 \}$ to be an ellipse.

Suppose, to the contrary, that
\[
        t:=\deg\psi>2.
\]
We shall use two Fischer decompositions. First, applying
Theorem~\ref{thm:reduction} to the quadratic datum gives
\begin{equation}\label{eq:two-decomp-1}
        |x|^2=\psi r+u,
        \qquad \Delta u=0.
\end{equation}
Let $d=\deg u$. Since $\psi\mid u-|x|^2$ and $t>2$, we have
$d\ge t$, and comparison of leading homogeneous terms in
\eqref{eq:two-decomp-1} gives $\psi_t\mid u_d$.
Thus, $\psi_t$ is a harmonic divisor.

Second, applying Theorem~\ref{thm:LR} (in contrapositive form) with $C=d$, provides a nonzero polynomial $f$ with a Fischer
decomposition
\begin{equation}\label{eq:two-decomp-2}
        f=\psi q+h,
        \qquad \Delta h=0,
\end{equation}
such that, writing $N=\deg h$,
\begin{equation}\label{eq:large-gap}
        \deg f<N-d.
\end{equation}
In particular $N>d$. Since the term $\psi q$ must cancel the
leading part of $h$, comparison of highest homogeneous terms in
\eqref{eq:two-decomp-2} gives
\[
        \psi_t\mid h_N.
\]

Using polar coordinates $z=x+iy=re^{i\theta}$, any nonzero
homogeneous harmonic polynomial of degree $L\ge1$ is, up to a rotation of coordinates and a multiplication by a nonzero real constant, equal to $\im z^L=r^L\sin(L\theta)$. In particular, its zero set consists
of $L$ distinct lines through the origin. 

Since $\psi_t$ divides a homogeneous harmonic polynomial $u_d$ of degree $d$,
it follows that $\psi_t$ is a product of $t$ distinct real
linear factors.
Choose coordinates so that one of the corresponding lines has direction
zero, and list their directions as $0=\theta_1<\theta_2<\cdots<\theta_t<\pi$.
Set $\theta_{j+t}=\theta_j+\pi$ for $1\le j\le t$.
In these coordinates, $u_d=c\,\im z^d$ for some nonzero
real constant $c$, so $\psi_t\mid u_d$ gives
$\theta_j\in\frac{\pi}{d}\ZZ$ for $1\le j\le2t$.

Since $f=\psi q+h$ and $N>\deg f$, we have $\psi_t\mid h_N$ which implies
(scaling each of $f,q,h$ by a nonzero constant if necessary) 
$h_N=\im z^N$.
Hence, 
$$h(z) = \im P(z),$$
for some monic complex polynomial $P(z)$ of degree $N$.

Set $\ell=\gcd(d,N)$ and $k=N/\ell$. Since $N>d$, we have
$k\ge2$. Both $u_d$ and $h_N$ vanish at each $\theta_j$, so
$d\theta_j,N\theta_j\in\pi\ZZ$. 
With $\ell=\gcd(d,N)$, the nodal lines of $\operatorname{Im}z^\ell$
are precisely the common nodal lines of $\operatorname{Im}z^d$
and $\operatorname{Im}z^N$. Consequently,
$\ell\theta_j\in\pi\mathbb{Z}$ for each $j=1,2,...,t$.

Note that, since $N=k\ell$, we have $(z^\ell)^k=z^N$, so $z^\ell$ is a $k$th root of the leading term of $P$. The next lemma from \cite[Proposition~3.1]{PopescuPampu2003} extends this to a higher-order approximate $k$th root of
$P$, namely, constructing a monic polynomial $Q$ of degree $\ell$ whose $k$th
power agrees with $P$ to order $\ell + 1$ near infinity.
Together with the large gap in degree, this approximation will force
$\im Q$ to decay along $\{\psi=0\}$ at infinity.

\begin{lemma}[Approximate root of a complex polynomial]\label{lem:approx-root}
Let $P\in\mathbb C[z]$ be monic of degree $N=k\ell$, where
$k\ge2$ and $\ell\ge1$ are integers. There is a unique monic
polynomial $Q$ of degree $\ell$ such that
\begin{equation}\label{eq:approximate-root}
 \deg(P-Q^k)\le N-\ell-1.
\end{equation}
\end{lemma}

\begin{proof}
This follows from successively matching the coefficients of $Q^k$ with those of $P$ in degrees
$N-1,\ldots,N-\ell$. The resulting equations form a triangular system:
each successive coefficient of $Q$ enters linearly with coefficient
$k$, while the remaining terms involve only coefficients already
determined.

To elaborate, let us write
\[
P(z)=z^N+b_1z^{N-1}+\cdots+b_N,
\qquad
Q(z)=z^\ell+a_1z^{\ell-1}+\cdots+a_\ell,
\]
where $N=k\ell$.  We determine $a_1,\ldots,a_\ell$
successively so that the coefficients of $Q^k$ agree with those of
$P$ in degrees $N-1,\ldots,N-\ell$.

For $1\le j\le \ell$, the coefficient of $z^{N-j}$ in $Q^k$ has
the form
\[
        k a_j+R_j(a_1,\ldots,a_{j-1}),
\]
where $R_j$ is a polynomial depending only on the coefficients
already determined.  Indeed, the term $k a_j$ comes from choosing
$a_jz^{\ell-j}$ from one of the $k$ factors of $Q^k$ and the leading
term $z^\ell$ from all the others.  Any other contribution to
$z^{N-j}$ involves at least two factors $a_i z^{\ell-i}$ with $i<j$.

Thus matching the coefficient of $z^{N-j}$ with $b_j$ gives
\[
        k a_j+R_j(a_1,\ldots,a_{j-1})=b_j,
\]
which determines $a_j$ uniquely, since $k\neq0$.  Proceeding
successively for $j=1,\ldots,\ell$ gives a unique monic polynomial
$Q$ of degree $\ell$ for which the coefficients of $P$ and $Q^k$
agree through degree $N-\ell$.  Therefore
\[
        \deg(P-Q^k)\le N-\ell-1,
\]
as desired.
\end{proof}

With $P$ as above, apply Lemma~\ref{lem:approx-root} to obtain
a monic polynomial $Q$ of degree $\ell$ satisfying
\eqref{eq:approximate-root}.
Now we make full use of the degree gap \eqref{eq:large-gap}. Since
$\ell\le d$, it gives $\deg f\le N-d-1\le N-\ell-1$.
Thus, both $f$ and $\im(P-Q^k)$ are $O(r^{N-\ell-1})$
as $r\to\infty$. Moreover, on $\{\psi=0\}$, $\im P=h$ coincides with $f$, so we have $\im(Q^k)=f-\im(P-Q^k)$, and hence we obtain
\begin{equation}\label{eq:Qkgrowth}
 \im(Q^k)=O(r^{N-\ell-1}), \quad \text{ as } r \rightarrow \infty \text{ along } \{ \psi = 0 \}.
\end{equation}

In order to apply Lemma \ref{lem:directions}, fix one of the angles $\theta$ for which $\psi_t(e^{i\theta})=0$, and consider a sequence
\[
        z_m=r_m e^{i\theta_m}\in\{\psi=0\},
        \qquad r_m\to\infty,\qquad \theta_m\to\theta.
\]
Since $Q$ is monic of degree $\ell$ and the angle $\theta$ satisfies $\ell\theta\in\pi\ZZ$, we have
\begin{equation}\label{eq:monicasymp}
        \lim_{m \rightarrow \infty} r_m^{-\ell}Q(z_m)
        = e^{i\ell\theta}\in\{1,-1\}.
\end{equation}

Factoring $Q^k-\overline Q^k$ gives
\begin{equation}
 \im(Q^k)
 =(\im Q)\sum_{s=0}^{k-1}Q^{k-1-s}\overline Q^{\,s}.
\end{equation}
Evaluating this equation at $z_m$, dividing both sides by
$r_m^{N-\ell}=r_m^{\ell(k-1)}$, and using the growth estimate
\eqref{eq:Qkgrowth}, we obtain, as $m \rightarrow \infty$,
\begin{equation}\label{eq:sumtrick}
 (\im Q(z_m))\, 
 \sum_{s=0}^{k-1}
\bigl(r_m^{-\ell}Q(z_m)\bigr)^{k-1-s}
\bigl(r_m^{-\ell}\overline{Q(z_m)}\bigr)^s
 =O(r_m^{-1}).
\end{equation}

Using \eqref{eq:monicasymp}, we notice that each summand in the above sum converges to $
(e^{i\ell\theta})^{k-1-s}(e^{-i\ell\theta})^s
=(e^{i\ell\theta})^{k-1} = \pm 1,
$ as $m \rightarrow \infty$.  Consequently, 
$$
\sum_{s=0}^{k-1}
\bigl(r_m^{-\ell}Q(z_m)\bigr)^{k-1-s}
\bigl(r_m^{-\ell}\overline{Q(z_m)}\bigr)^s
\longrightarrow
k(e^{i\ell\theta})^{k-1}=\pm k\ne0.
$$
Together with \eqref{eq:sumtrick}, this implies 
\[
 \im Q(z_m)=O(r_m^{-1})\longrightarrow0.
\]
Since $\theta$ and the sequence $(z_m)$ were arbitrary,
Lemma~\ref{lem:directions} shows that
\[
 \im Q(z)\longrightarrow0
 \qquad\text{as }|z|\longrightarrow\infty
 \text{ with }\psi(z)=0.
\]
Applying Theorem~\ref{thm:decay} (asymptotic nullstellensatz) gives $\psi\mid\im Q$.
Since $\im Q$ vanishes on $\partial\Omega$, the maximum principle
implies $\im Q=0$ in $\Omega$. Hence, $\im Q$, being a polynomial,
is identically zero.  Thus, $Q$ is constant, contrary to
$\deg Q=\ell\ge1$.
This completes the proof of Theorem~\ref{thm:main}.

\section{Concluding remarks}\label{sec:concl}

\subsection{The higher-dimensional case}

The only part of the proof that is essentially planar is the application of Lemma~\ref{lem:approx-root}, which relies on complex variable representation of planar harmonic functions along with the special form of harmonic divisors in two dimensions.  Hence, one possible strategy for approaching the higher-dimensional conjecture is to pursue a substitute for the
approximate-root construction that plays the same role, namely, converts the large gap in degree provided by Theorem \ref{thm:LR} into a nonzero harmonic polynomial tending to zero as $r \rightarrow \infty$ along $\{\psi=0\}$. The
asymptotic Nullstellensatz would then imply that this
polynomial is divisible by $\psi$, and hence vanishes on
$\partial\Omega$, contradicting the maximum principle.

In the plane, every homogeneous harmonic divisor is a product of
distinct real linear factors. In higher dimensions, harmonic
divisors need not split into linear factors, and their structure
is much less understood. Even for quadratic divisors, the problem
leads to subtle questions concerning zeros of classical orthogonal
polynomials; see \cite{Render2}. For further results and open
questions concerning factorization of harmonic polynomials in
three variables, see \cite{Gichev2022}.
A related question of Agranovsky \cite{Agranovsky2000} concerns
the asymptotic dimension, as the degree tends to infinity,
of the space of homogeneous harmonic polynomials divisible
by a fixed homogeneous polynomial; see also
\cite[Question~2.4]{LuRe}. A better understanding of this question
may also be useful in pursuing the higher-dimensional conjecture.
Related questions about hypersurfaces contained in the nodal sets
of eigenfunctions of different eigenvalues are studied by Bourgain
and Rudnick~\cite{BourgainRudnick2011}; see especially their
discussion of spherical harmonics and common zeros of Legendre
polynomials in Section~1.4.

\subsection{Bijectivity of the Fischer operator}

Chamberland and Siegel \cite{ChSi} asked for which real algebraic
curves in the plane every polynomial agrees on the curve with a
harmonic polynomial. They called this the \emph{Basic Problem}.
For the curve $\{\psi=0\}$, surjectivity of $F_\psi$ supplies
such a harmonic polynomial by Proposition~\ref{prop:Fischer}.
The proof of Theorem~\ref{thm:main} gives a degree bound when
$F_\psi$ is also injective.

\begin{corollary}
Let $\psi\in\RR[x,y]$. If the Fischer operator
$F_\psi:\RR[x,y]\to\RR[x,y]$ is bijective, then $\deg\psi\le 2$.
\end{corollary}

\begin{proof}
Suppose that $\deg\psi>2$. Surjectivity supplies the Fischer
decompositions used in the proof of Theorem~\ref{thm:main}.
The same argument then produces a monic polynomial $Q$ of positive
degree such that $\psi\mid\im Q$. At this point injectivity takes
the place of the maximum principle. Indeed, writing $\im Q=\psi a$,
we have $F_\psi(a)=0$ since $\im Q$ is harmonic. Thus $a=0$,
so $\im Q$ vanishes identically, contrary to $\deg Q>0$.
\end{proof}

\subsection{Bergman orthogonal polynomials}

Let $\{p_n\}_{n\ge0}$ be the Bergman polynomials of a bounded planar
domain $\Omega$, orthonormal with respect to area measure, and write
\[
    zp_n=\sum_{j=0}^{n+1}a_{j,n}p_j.
\]
On an ellipse this is a three-term recurrence. Putinar and Stylianopoulos \cite{PutSty} call a recurrence \emph{finite-term} if
each fixed $p_j$ eventually drops out of these expansions, that is,
$a_{j,n}=0$ for $n>N(j)$. 

Let $\Omega$ be a bounded simply connected planar domain.  Under the assumption that the 
complex polynomials are dense in the Bergman space $L_a^2(\Omega)$ of analytic functions, Putinar and Stylianopoulos
\cite[Theorem~1]{PutSty} proved that the finite-term condition is equivalent to property \eqref{eq:KS}.  Using this equivalence, we obtain the following characterization
of ellipses as a corollary of Theorem~\ref{thm:main}.

\begin{corollary}
Let $\Omega\subset\mathbb C$ be a bounded simply connected domain
such that $\mathbb C[z]$ is dense in $L_a^2(\Omega)$. Then its
Bergman polynomials satisfy a finite-term recurrence in the sense
of \cite{PutSty} if and only if $\Omega$ is an ellipse.
\end{corollary}

Related characterizations of ellipses under the stronger
requirement of a three-term recurrence were obtained by
Duren~\cite{Duren} for polynomials orthogonal on a curve and
by Gustafsson--Putinar~\cite{GusPut} for exponential orthogonal
polynomials.

\subsection{Bergman projection}

Let $\Omega$ be a bounded planar domain with $C^\infty$ boundary,
and let $B_\Omega$ be the orthogonal projection of $L^2(\Omega)$
onto $L_a^2(\Omega)$. If $u$ is the harmonic extension of the
boundary values of a polynomial $q(z,\bar z)$, then
\[
    B_\Omega(\partial_z q)=\partial_z u.
\]
Indeed, $\partial_z u$ is holomorphic, and since $q-u$ vanishes
on the boundary, integration by parts shows that $\partial_z(q-u)$
is orthogonal to $L_a^2(\Omega)$. Legg \cite[Proposition~2.1]{Legg2016}
used this identity to show that $B_\Omega$ preserves polynomials
precisely when $\Omega$ satisfies \eqref{eq:KS}. On ellipsoids in
$\mathbb C^n$ he proved the stronger assertion that projection does
not increase the degree of a polynomial \cite[Theorem~3.1]{Legg2016}.
In the plane, his equivalence and Theorem~\ref{thm:main} give the
following characterization.

\begin{corollary}
Let $\Omega\subset\mathbb C$ be a bounded domain with $C^\infty$
boundary. Then
\[
    B_\Omega\bigl(\mathbb C[z,\bar z]\bigr)\subseteq\mathbb C[z]
\]
if and only if $\Omega$ is an ellipse.
\end{corollary}

\subsection{Functional equations}

Hansen and Shapiro \cite{HanSha} studied the functional equation
\begin{equation}\label{eq:HS-functional}
    F(P(\zeta))-G(Q(\zeta))=k(\zeta)
\end{equation}
for fixed polynomials $P,Q$ and meromorphic $k$, in connection with
harmonic continuation across analytic curves (see also \cite{HanShaGraphs} for the case $k=0$).   Ebenfelt \cite{Eben92} studied this continuation problem for
real-entire boundary data, showing how the geometry of the domain
determines the possible singularities of the solution.

To see how \eqref{eq:HS-functional} arises in the Dirichlet problem,
let $P:E\to\partial\Omega$ parametrize the boundary and put
$Q(\zeta)=\overline{P(\zeta)}$ on $E$. A polynomial datum
$K(z,\bar z)$ pulls back to $k=K(P,Q)$. Since every complex-valued
harmonic polynomial has the form $F(z)-G(\bar z)$, extending this
datum amounts to solving \eqref{eq:HS-functional} on $E$ with
one-variable polynomials $F,G$. On the unit circle, for instance,
$P(\zeta)=\zeta$ and $Q(\zeta)=\zeta^{-1}$, and one solves the
equation by separating the nonnegative and negative powers.
Applying Theorem~\ref{thm:main} to this formulation of the
Dirichlet problem gives the following corollary.

\begin{corollary}
Let $\Omega\subset\mathbb C$ be a bounded domain, with $P,Q$ as
above. Then \eqref{eq:HS-functional} has a polynomial solution
$F,G$ on $E$ for every $k\in\mathbb C[P,Q]$ if and only if
$\Omega$ is an ellipse.
\end{corollary}

For a related characterization of disks by rational solvability of
the Dirichlet problem with rational boundary data, see Bell, Ebenfelt,
Khavinson, and Shapiro \cite[Theorem~1]{BEKS2006}.

\subsection*{Acknowledgments and statement on the use of artificial intelligence}
The first author acknowledges support from the Simons Foundation
(grant 712397) and thanks OpenAI for providing access to its models
through the ChatGPT for Academic Researchers program.
The first author used GPT-6 (Astra) to help digest the statements
and proofs of Lemmas~6.1 and~6.2 in \cite{SZ}. Feedback from these
exchanges also helped the authors formulate preliminary versions of some of the results in this
paper. The authors contributed their own mathematical ideas and
wrote the proofs in their final form.

\bibliographystyle{alpha-initials}
\bibliography{ref}

@incollection{Agranovsky2000,
  author    = {Agranovsky, Mark},
  title     = {On a problem of injectivity for the {Radon} transform on a paraboloid},
  booktitle = {Analysis, Geometry, Number Theory: The Mathematics of Leon Ehrenpreis},
  series    = {Contemporary Mathematics},
  volume    = {251},
  pages     = {1--14},
  publisher = {American Mathematical Society},
  address   = {Providence, RI},
  year      = {2000},
  doi       = {10.1090/conm/251/03856}
}

@book{ArGa01,
  author    = {Armitage, David H. and Gardiner, Stephen J.},
  title     = {Classical Potential Theory},
  series    = {Springer Monographs in Mathematics},
  publisher = {Springer},
  address   = {London},
  year      = {2001},
  doi       = {10.1007/978-1-4471-0233-5}
}

@article{BEKS2006,
  author    = {Bell, S. R. and Ebenfelt, P. and Khavinson, D. and Shapiro, H. S.},
  title     = {On the classical {D}irichlet problem in the plane with rational data},
  journal   = {J. Anal. Math.},
  volume    = {100},
  pages     = {157--190},
  year      = {2006},
  doi       = {10.1007/BF02916759}
}

@book{BCR98,
  author    = {Bochnak, Jacek and Coste, Michel and Roy, Marie-Fran\c{c}oise},
  title     = {Real Algebraic Geometry},
  series    = {Ergebnisse der Mathematik und ihrer Grenzgebiete. 3. Folge},
  volume    = {36},
  publisher = {Springer},
  address   = {Berlin},
  year      = {1998},
  doi       = {10.1007/978-3-662-03718-8}
}

@article{BourgainRudnick2011,
  author    = {Bourgain, Jean and Rudnick, Ze{\'e}v},
  title     = {On the nodal sets of toral eigenfunctions},
  journal   = {Invent. Math.},
  volume    = {185},
  number    = {1},
  pages     = {199--237},
  year      = {2011},
  doi       = {10.1007/s00222-010-0307-2}
}

@incollection{BC,
  author    = {Brelot, M. and Choquet, G.},
  title     = {Polyn\^omes harmoniques et polyharmoniques},
  booktitle = {Second colloque sur les \'equations aux d\'eriv\'ees partielles, {B}ruxelles, 1954},
  pages     = {45--66},
  publisher = {Georges Thone, Li\`ege; Masson \& Cie, Paris},
  year      = {1955}
}

@article{ChSi,
  author    = {Chamberland, Marc and Siegel, David},
  title     = {Polynomial solutions to {D}irichlet problems},
  journal   = {Proc. Amer. Math. Soc.},
  volume    = {129},
  number    = {1},
  pages     = {211--217},
  year      = {2001},
  doi       = {10.1090/S0002-9939-00-05512-X}
}

@article{Duren,
  author    = {Duren, Peter L.},
  title     = {Polynomials orthogonal over a curve},
  journal   = {Michigan Math. J.},
  volume    = {12},
  number    = {3},
  pages     = {313--316},
  year      = {1965},
  doi       = {10.1307/mmj/1028999366}
}

@article{Eben92,
  author    = {Ebenfelt, P.},
  title     = {Singularities encountered by the analytic continuation of solutions to {D}irichlet's problem},
  journal   = {Complex Variables Theory Appl.},
  volume    = {20},
  number    = {1--4},
  pages     = {75--91},
  year      = {1992}
}

@article{Gard93,
  author    = {Gardiner, Stephen J.},
  title     = {The {Dirichlet} problem with non-compact boundary},
  journal   = {Math. Z.},
  volume    = {213},
  number    = {1},
  pages     = {163--170},
  year      = {1993},
  doi       = {10.1007/BF03025715}
}

@article{Gichev2022,
  author    = {Gichev, V. M.},
  title     = {Completely Reducible Factors of Harmonic Polynomials of Three Variables},
  journal   = {Siberian Adv. Math.},
  volume    = {32},
  number    = {2},
  pages     = {94--101},
  year      = {2022},
  doi       = {10.1134/S1055134422020031}
}

@article{GusPut,
  author    = {Gustafsson, Bj{\"o}rn and Putinar, Mihai},
  title     = {Finite term relations for the exponential orthogonal polynomials},
  journal   = {Math. Model. Nat. Phenom.},
  volume    = {15},
  pages     = {Article 5, 25 pp.},
  year      = {2020},
  doi       = {10.1051/mmnp/2019025}
}

@article{HanShaGraphs,
  author    = {Hansen, Lowell J. and Shapiro, Harold S.},
  title     = {Graphs and functional equations},
  journal   = {Ann. Acad. Sci. Fenn. Ser. A I Math.},
  volume    = {18},
  pages     = {125--146},
  year      = {1993}
}

@article{HanSha,
  author    = {Hansen, Lowell J. and Shapiro, Harold S.},
  title     = {Functional equations and harmonic extensions},
  journal   = {Complex Variables Theory Appl.},
  volume    = {24},
  number    = {1--2},
  pages     = {121--129},
  year      = {1994},
  doi       = {10.1080/17476939408814705}
}

@article{KS4,
  author    = {Khavinson, D. and Shapiro, H. S.},
  title     = {Dirichlet's problem when the data is an entire function},
  journal   = {Bull. London Math. Soc.},
  volume    = {24},
  number    = {5},
  pages     = {456--468},
  year      = {1992},
  doi       = {10.1112/blms/24.5.456}
}

@incollection{KhSt,
  author    = {Khavinson, D. and Stylianopoulos, N.},
  title     = {Recurrence relations for orthogonal polynomials and algebraicity of solutions of the {D}irichlet problem},
  booktitle = {Around the research of {V}ladimir {M}az'ya. {II}},
  series    = {Int. Math. Ser. (N. Y.)},
  volume    = {12},
  pages     = {219--228},
  publisher = {Springer, New York},
  year      = {2010},
  doi       = {10.1007/978-1-4419-1343-2_9}
}

@article{KhavLundNotices,
  author    = {Khavinson, D. and Lundberg, E.},
  title     = {A tale of ellipsoids in potential theory},
  journal   = {Notices Amer. Math. Soc.},
  volume    = {61},
  number    = {2},
  pages     = {148--156},
  year      = {2014},
  doi       = {10.1090/noti1082}
}

@book{KhLu,
  author    = {Khavinson, Dmitry and Lundberg, Erik},
  title     = {Linear holomorphic partial differential equations and classical potential theory},
  series    = {Mathematical Surveys and Monographs},
  volume    = {232},
  pages     = {x+214},
  publisher = {American Mathematical Society, Providence, RI},
  year      = {2018},
  isbn      = {978-1-4704-3780-0}
}

@article{Lame1837,
  author    = {Lam{\'e}, Gabriel},
  title     = {M{\'e}moire sur les surfaces isothermes dans les corps solides homog{\`e}nes en {\'e}quilibre de temp{\'e}rature},
  journal   = {J. Math. Pures Appl.},
  volume    = {2},
  pages     = {147--183},
  year      = {1837},
  url       = {https://www.numdam.org/item/JMPA_1837_1_2__147_0/}
}

@article{Lame1839,
  author    = {Lam{\'e}, Gabriel},
  title     = {M{\'e}moire sur l'\'equilibre des temp{\'e}ratures dans un ellipso{\"i}de \`a trois axes in{\'e}gaux},
  journal   = {J. Math. Pures Appl.},
  volume    = {4},
  pages     = {126--163},
  year      = {1839},
  url       = {https://www.numdam.org/item/JMPA_1839_1_4__126_0/}
}

@article{Legg2016,
  author    = {Legg, Alan R.},
  title     = {The {Khavinson--Shapiro} conjecture and the {Bergman} projection in one and several complex variables},
  journal   = {Comput. Methods Funct. Theory},
  volume    = {16},
  number    = {2},
  pages     = {231--242},
  year      = {2016},
  doi       = {10.1007/s40315-015-0135-x}
}

@article{LuRe,
  author    = {Lundberg, E. and Render, H.},
  title     = {The {Khavinson--Shapiro} conjecture and polynomial decompositions},
  journal   = {J. Math. Anal. Appl.},
  volume    = {376},
  number    = {2},
  pages     = {506--513},
  year      = {2011},
  doi       = {10.1016/j.jmaa.2010.09.069}
}

@incollection{PopescuPampu2003,
  author    = {Popescu-Pampu, Patrick},
  title     = {Approximate roots},
  booktitle = {Valuation theory and its applications, Vol. II},
  series    = {Fields Institute Communications},
  volume    = {33},
  pages     = {285--321},
  publisher = {American Mathematical Society},
  address   = {Providence, RI},
  year      = {2003},
  doi       = {10.1090/fic/033/17},
  url       = {https://arxiv.org/abs/2502.14408}
}

@article{PutSty,
  author    = {Putinar, M. and Stylianopoulos, N. S.},
  title     = {Finite-term relations for planar orthogonal polynomials},
  journal   = {Complex Anal. Oper. Theory},
  volume    = {1},
  number    = {3},
  pages     = {447--456},
  year      = {2007},
  doi       = {10.1007/s11785-007-0013-2}
}

@article{Render,
  author    = {Render, H.},
  title     = {Real {B}argmann spaces, {F}ischer decompositions, and sets of uniqueness for polyharmonic functions},
  journal   = {Duke Math. J.},
  volume    = {142},
  number    = {2},
  pages     = {313--352},
  year      = {2008},
  doi       = {10.1215/00127094-2008-008}
}

@article{Render2,
  author    = {Render, Hermann},
  title     = {Harmonic divisors and rationality of zeros of {J}acobi polynomials},
  journal   = {Ramanujan J.},
  volume    = {31},
  number    = {3},
  pages     = {257--270},
  year      = {2013},
  doi       = {10.1007/s11139-013-9475-1}
}

@article{Render2016,
  author    = {Render, Hermann},
  title     = {A characterization of the {Khavinson--Shapiro} conjecture via {F}ischer operators},
  journal   = {Potential Anal.},
  volume    = {45},
  number    = {3},
  pages     = {539--543},
  year      = {2016},
  doi       = {10.1007/s11118-016-9555-0}
}

@misc{SZ,
  author    = {Shao, Feng and Zhan, Weicheng},
  title     = {Proof of the planar {Khavinson--Shapiro} conjecture},
  year      = {2026},
  note      = {Preprint, arXiv:2608.29909v1},
  url       = {https://arxiv.org/abs/2608.29909v1}
}

@article{Vinzant2012,
  author    = {Vinzant, Cynthia},
  title     = {Real radical initial ideals},
  journal   = {J. Algebra},
  volume    = {352},
  number    = {1},
  pages     = {392--407},
  year      = {2012},
  doi       = {10.1016/j.jalgebra.2011.11.028},
  url       = {https://www.sciencedirect.com/science/article/pii/S0021869311006971}
}

\end{document}